\documentclass[11pt,reqno]{amsart}
\usepackage[T1]{fontenc}
\usepackage{lmodern,amssymb,mathtools,microtype}
\usepackage[a4paper,textwidth=143mm,textheight=241mm,centering]{geometry}
\usepackage{needspace}
\usepackage{tikz}
\usepackage[all]{xy}
\usetikzlibrary{arrows.meta}
\usepackage[hidelinks]{hyperref}

\newtheorem{mainthm}{Theorem}

\newtheorem{lemma}{Lemma}[section]
\newtheorem{proposition}[lemma]{Proposition}
\newtheorem{corollary}[lemma]{Corollary}
\theoremstyle{remark}

\DeclareMathOperator{\Hom}{Hom}
\DeclareMathOperator{\Ext}{Ext}
\DeclareMathOperator{\End}{End}
\DeclareMathOperator{\rad}{rad}
\DeclareMathOperator{\gldim}{gldim}
\DeclareMathOperator{\pd}{pd}
\DeclareMathOperator{\soc}{soc}
\DeclareMathOperator{\im}{im}
\newcommand{\T}{\mathcal T}
\newcommand{\F}{\mathcal F}

\title[Spherical algebras and acyclic Gabriel quivers]{Spherical algebras and acyclic Gabriel quivers}
\author[Y. Hua]{Yuhui Hua\textsuperscript{*}}
\thanks{\textsuperscript{*}Corresponding author.}
\address{School of Mathematical Sciences, Shanghai Jiao Tong University,
Shanghai 200240, P.~R.~China}
\email{huayuhui@sjtu.edu.cn}
\author[S.-J. Li]{Shun-Jie Li}
\address{School of Mathematical Sciences, Shanghai Jiao Tong University,
Shanghai 200240, P.~R.~China}
\email{lishunjie@sjtu.edu.cn}

\hypersetup{
  pdftitle={Spherical algebras and acyclic Gabriel quivers},
  pdfsubject={Representation theory of Artin algebras}
}

\begin{document}
\raggedbottom
\begin{abstract}
Let $A$ be an Artin algebra. 
We prove that the Gabriel quiver $Q_A$ of $A$ is acyclic if and only if, 
for each strongly connected component of $Q_A$, the corresponding corner algebra is left Kasch and has a simple right module of finite projective dimension. 
As an application, we show that, if $A$ is a spherical or cospherical Artin algebra, then the Gabriel quiver of $A$ is acyclic, answering Question~1.10 negatively in \cite{BHMPT}. 
We further prove that the pair $(\T_A,\F_A)$ is a split torsion pair in $A\text{-}\mathrm{mod}$ if and
only if $A$ is a direct product of a self-injective algebra
and a spherical algebra, where $\T_A={}^{\perp_0}A$ and $\F_A$ is the full subcategory of torsionless modules.
\end{abstract}
\maketitle

\section{Introduction}

Let $A$ be an Artin algebra.
Throughout this paper, all modules are assumed to be finitely generated. Unless otherwise stated, modules are left modules.
We denote by $A\text{-}\mathrm{mod}$ and $\mathrm{mod}A$ the categories of finitely generated left and right $A$-modules, respectively.
We use $\Ext_A$ for left modules and $\Ext_{A^{\mathrm{op}}}$ for right modules, and write $D$ for the standard duality for Artin algebras \cite[Chapter~II, \S3]{ARS}.

\medskip

A \emph{strongly connected component} of a quiver $Q$
is a maximal set $C$ of vertices such that for any
$i,j\in C$, there is an oriented path from $i$ to $j$, possibly of length zero.
A \emph{connected component} of $Q$ is a maximal set
$C$ of vertices such that for any $i,j\in C$, there is a path from $i$ to $j$ in the underlying undirected graph of $Q$, possibly of length zero.
We identify a set of vertices $C$ of a quiver $Q$  with the full subquiver induced by the vertices in $C$.

\medskip

Let $S_1,\ldots,S_n$ be a complete set of pairwise non-isomorphic simple left $A$-modules.
Following \cite[Chapter~III, \S1, p.~69]{ARS}, we denote by $Q_A$ the Gabriel quiver of $A$, with valuations omitted. 
Its vertices are $1,\ldots,n$, and there is an arrow $i\to j$ if and only if $\Ext_A^1(S_i,S_j)\neq 0$.
Fix a decomposition $1_A=e_1+\cdots+e_m$ into pairwise orthogonal primitive idempotents.
For each strongly connected component $C$ of the Gabriel quiver $Q_A$ of $A$, put
\[e_C=\sum \{e_j\mid \mathrm{top}(Ae_j)\cong S_i \text{ for some }i\in C\}\]
and put $B_C=e_CAe_C$.
We call $B_C$ the \emph{corner algebra} of $A$ associated with $C$; see \cite[p.~971]{Xi}.
Recall that $A$ is \emph{left Kasch} if every simple left $A$-module embeds into the left regular module ${}_AA$ \cite[Section~2.4]{Ringel}.
A finitely generated right $A$-module $M$ is \emph{spherical} if $\pd M<\infty$ and $\Ext_{A^{\mathrm{op}}}^i(M,A)=0$ for each $0<i<\pd M$; see \cite[Chapter~2]{AB}.
Following \cite[Definitions~2.1--2.2]{BHMPT}, we call $A$ \emph{spherical} if every indecomposable finitely generated right $A$-module is spherical, 
\emph{cospherical} if $A^{\mathrm{op}}$ is spherical, 
and \emph{bispherical} if $A$ is both spherical and cospherical.

\medskip

Spherical and cospherical Artin algebras have finite global dimension.
For finite-dimensional algebras over an algebraically closed field, finite global dimension rules out loops in the Gabriel
quiver. 
Indeed, by Morita equivalence, we may assume that the algebra is basic, in which case every simple module is one-dimensional.
The assertion then follows from the strong no loop theorem of Igusa, Liu and Paquette \cite[Theorem~2.2]{ILP}, which states that $\Ext_{A^{\mathrm{op}}}^1(S,S)=0$ if $A$ is a finite-dimensional $k$-algebra and $S$ is a simple right $A$-module of $k$-dimension one with finite projective or injective dimension.
However, finite global dimension does not rule out (longer) oriented cycles.
For example, the algebra given by the quiver
\scalebox{0.75}{$\xymatrix{1 \ar@/^/[r]^a & 2 \ar@/^/[l]^b}$}
with the relation $ba=0$ has global dimension two.

\medskip

Bauwens, Hanihara, Marczinzik, Plogmann and Thomm proved that every spherical or cospherical finite-dimensional algebra of finite representation type is representation-directed; see \cite[Theorem~1.7]{BHMPT}.
Thus the Gabriel quiver is acyclic.
They asked whether, without the assumption of finite representation type, the Gabriel quiver of a bispherical algebra can contain an oriented cycle \cite[Question~1.10]{BHMPT}.
Our first result gives a negative answer to this question.

\Needspace{13\baselineskip}
\begin{mainthm}\label{thm:acyclicity}
Let $A$ be an Artin algebra. The following conditions are equivalent.
\begin{enumerate}
\item The Gabriel quiver $Q_A$ of $A$ is acyclic.
\item For each strongly connected component $C$ of $Q_A$, the algebra $B_C$ is left Kasch and has a simple right module of finite projective dimension.
\end{enumerate}
\end{mainthm}

\begin{corollary}\label{cor:spherical}
The Gabriel quiver of a spherical or cospherical Artin algebra is acyclic.
\end{corollary}

For algebras of finite global dimension,
Theorem~\ref{thm:acyclicity} shows that $Q_A$ is acyclic if and only if $B_C$ is left Kasch for every strongly connected component $C$ of $Q_A$.
The converse of Corollary~\ref{cor:spherical} does not hold in general; see \cite[Example~5.3]{BHMPT}.
\medskip

For a spherical algebra, the proof of Corollary~\ref{cor:spherical} uses finite global dimension and the splitting of the following pair in the category $A\text{-}\mathrm{mod}$. 
Put
\[\begin{aligned}
\T_A&={}^{\perp_0}A=\{X\in A\text{-}\mathrm{mod}\mid \Hom_A(X,A)=0\},\\ \F_A&=\{X\in A\text{-}\mathrm{mod}\mid X\text{ is torsionless}\}.
\end{aligned}\]
Here a module is \emph{torsionless} if it embeds into a finitely generated projective module. 
For a finite-dimensional algebra $A$ of finite global dimension, \cite[Theorem~3.1]{BHMPT} applied to $A^{\mathrm{op}}$ shows that $(\T_A,\F_A)$ is a split torsion pair if and only if $A$ is spherical.
We further show that for any Artin algebra $A$, $(\mathcal{T}_A,\mathcal{F}_A)$ is a split torsion pair if and only if $A$ is a product of a self-injective algebra and a spherical algebra.

\Needspace{13\baselineskip}
\begin{mainthm}\label{thm:decomposition}
Let $A$ be an Artin algebra. The following conditions are equivalent.
\begin{enumerate}
\item $(\T_A,\F_A)$ is a split torsion pair in $A\text{-}\mathrm{mod}$.
\item Every indecomposable finitely generated right $A$-module $M$ satisfies
\[
\Ext_{A^{\mathrm{op}}}^i(M,A)=0 \qquad (0<i<\pd M).
\]
For $M$ of infinite projective dimension, the condition requires vanishing in every positive degree.
\item There is a decomposition $A\cong S\times H$, where $S$ is self-injective and $H$ is spherical with acyclic Gabriel quiver, allowing either $S$ or $H$ to be zero.
\end{enumerate}
Moreover, suppose that $A$ satisfies the above equivalent conditions.
Let $C_1,\ldots,C_t$ be all the strongly connected components of $Q_A$ containing oriented cycles.
Then each $C_i$ is a connected component of $Q_A$, and one may take $S=\prod_{i=1}^t B_{C_i}$ in \textup{(3)}.
\end{mainthm}

It follows from Theorem~\ref{thm:decomposition} that if $(\T_A,\F_A)$ is a split torsion pair, then $B_C$ is left Kasch for every strongly connected component $C$ of $Q_A$.
Moreover, if $(\T_A,\F_A)$ is a split torsion pair, a simple right $A$-module has infinite projective dimension if and only if the corresponding vertex of $Q_A$ lies on an oriented cycle; see Corollary~\ref{cor:infinite-pd}.

\section{Split torsion pairs and corner algebras}

We first observe that the statements of Theorems~A and~B are Morita invariant.
Indeed, Morita equivalences preserve simple modules, projective modules and projective dimensions.
They also induce isomorphisms between Gabriel quivers and Morita equivalences between corresponding corner algebras.
Note that a simple module is torsionless if and only if it embeds into the regular module.
Since torsionlessness is preserved under Morita equivalence, so is the left Kasch condition.

Since every finitely generated projective module is a direct summand of a finite direct sum of copies of the regular module, 
the vanishing of Hom and Ext groups with target the regular module is preserved under Morita equivalence.
Thus both the splitting of $(\T_A,\F_A)$ and being spherical are Morita invariant.
Furthermore, a Morita equivalence induces a bijection between central idempotents and induces Morita equivalences between the corresponding direct factors.
Self-injectivity is also Morita invariant.

Therefore, throughout the rest of the paper, we may assume that $A$ is a basic Artin algebra \cite[Chapter~II, \S1]{ARS}.
Fix a decomposition $1=e_1+\cdots+e_n$ into pairwise orthogonal primitive idempotents  such that $S_i\cong\mathrm{top}(Ae_i)$ for each $1\leq i\leq n$.
Put $J=\rad A$ and $P_i=Ae_i$. 
Denote by $Q_A$ the Gabriel quiver of $A$. 
We compose arrows from right to left. 
That is, for two arrows $i\xrightarrow{a}j\xrightarrow{b}k$, their composition is denoted by $ba$.
Thus, there is an arrow $i\to j$ in $Q_A$ if and only if $e_j(J/J^2)e_i\neq 0$, or equivalently,
$\operatorname{Ext}_A^1(S_i,S_j)\neq 0$, or equivalently, $\operatorname{Ext}_{A^{\mathrm{op}}}^1(DS_j,DS_i)\neq 0$, where $S_i=\operatorname{top}P_i$ is the simple left module at $i$ \cite[Chapter~III, \S1]{ARS}. 
If $i\ne j$ and $e_jAe_i\ne0$, then $e_jJe_i\neq 0$, and hence there is an oriented path from $i$ to $j$.
Similarly, $e_iJe_i=0$ if no oriented cycle passes through $i$.

Let $i$ and $j$ be vertices of $Q_A$. 
If there is an oriented path from $i$ to $j$, possibly of length zero, then $i$ is called a \emph{predecessor} of $j$. 
A set of vertices is said to be \emph{closed under predecessors} if it contains all predecessors of each of its vertices.

Recall that a pair $(\T,\F)$ of full subcategories of $A\text{-}\mathrm{mod}$ is called a \emph{torsion pair} if $\Hom_A(\T,\F)=0$ and every $X\in A\text{-}\mathrm{mod}$
admits a short exact sequence
\[0\longrightarrow T\longrightarrow X
\longrightarrow F\longrightarrow 0\]
with $T\in\T$ and $F\in\F$.
A torsion pair is \emph{split} if every such short exact sequence splits.
Note that $\Hom_A(\T_A,\F_A)=0$ and that both
$\T_A$ and $\F_A$ are closed under finite direct sums
and direct summands.
Thus, by the Krull--Schmidt theorem, $(\T_A,\F_A)$ is
a split torsion pair if and only if every indecomposable
left $A$-module belongs to either $\T_A$ or $\F_A$.

The following lemma extends the equivalence of \textup{(ii)} and \textup{(iii)} in \cite[Theorem~3.1]{BHMPT}, applied to $A^{\mathrm{op}}$, to Artin algebras without any assumption on the global dimension.

\begin{lemma}\label{lem:ext}
$(\T_A,\F_A)$ is a split torsion pair if and only if $\Ext^1_{A^{\mathrm{op}}}(M,A)=0$ for every indecomposable finitely generated right $A$-module $M$ with $\pd M\ge2$.
\end{lemma}

\begin{proof}
Assume that $(\mathcal T_A,\mathcal F_A)$ is a split torsion pair. 
Let $M$ be an indecomposable finitely generated right $A$-module with $\pd M\geq 2$. 
By the transpose correspondence; see \cite[Chapter~IV, \S1]{ARS}, there is an indecomposable nonprojective left $A$-module $X$ such that $M\cong\operatorname{Tr}X$. 
Take a minimal projective presentation of $X$
\[
P_1\longrightarrow P_0\longrightarrow X\longrightarrow0.
\]
Denote both $\Hom_A(-,A)$ on left $A$-modules and $\Hom_{A^{\mathrm{op}}}(-,A)$ on right $A$-modules by $(-)^*$.
By definition of transpose, we have the following exact sequence
\begin{equation}\tag{$\star$} \label{star}
    0\longrightarrow X^*
\longrightarrow P_0^*
\longrightarrow P_1^*
\longrightarrow M
\longrightarrow0.
\end{equation}
Since $\pd M\geq2$, we must have $X^*\neq0$. Indeed, if $X^*=0$, this exact sequence would give $\pd M\leq1$. 
Thus $\Hom_A(X,A)\neq0$, so $X\notin\mathcal T_A$. 
Since the torsion pair is split, every indecomposable module belongs to either $\mathcal T_A$ or $\mathcal F_A$. 
Hence $X\in\mathcal F_A$, that is, $X$ is torsionless. 
By the Auslander--Bridger evaluation sequence \cite[Proposition~2.6]{AB}, we have $\Ext^1_{A^{\mathrm{op}}}(M,A) \cong\ker(X\longrightarrow X^{**})=0.$

Conversely, assume that $\Ext^1_{A^{\mathrm{op}}}(M,A)=0 $ for every indecomposable finitely generated right $A$-module $M$ with $\pd M\geq2$.
Let $X$ be an indecomposable finitely generated left $A$-module. 
If $X$ is projective, then $X$ is torsionless. Otherwise, put $M=\operatorname{Tr}X$.

Observe that $\pd M\leq1$ if and only if $X^*=0$.
Indeed, by (\ref{star}), if $X^*=0$, then $\pd M\leq1$. 
And if $\pd M\leq1$, then $\im(P_0^*\to P_1^*)$ is projective, hence $X^*$ is a direct summand of $P_0^*$. 
If $X^*\neq0$, applying $(-)^*$ to the split inclusion $X^*\hookrightarrow P_0^*$ yields a split epimorphism $P_0\cong P_0^{**}\twoheadrightarrow X^{**}$. 
By functoriality of the evaluation map, this epimorphism factors through $X\to X^{**}$, which is therefore surjective. 
Since $X^{**}$ is a nonzero projective module, this surjection splits, giving $X$ a nonzero projective direct summand, a contradiction.

If $X^*=0$, then $X\in\mathcal T_A$. Otherwise, $\pd M\geq2$. 
By assumption, $\Ext^1_{A^{\mathrm{op}}}(M,A)=0$. 
The Auslander--Bridger evaluation sequence shows that the canonical map $X\longrightarrow X^{**}$ is injective. 
Thus $X$ is torsionless, i.e. $X\in\mathcal F_A$.
Consequently, every indecomposable finitely generated left $A$-module belongs to $\mathcal T_A$ or $\mathcal F_A$. 
Since $\Hom_A(\mathcal T_A,\mathcal F_A)=0$, the pair $(\T_A,\F_A)$ is a split torsion pair.
\end{proof}

\begin{lemma}\label{lem:restriction}
Let $U$ be a set of vertices of $Q_A$ closed under
predecessors, and put $u=e_U=\sum_{i\in U} e_i$ and $A'=uAu$.
Then $Q_{A'}$ is the full subquiver of $Q_A$ on $U$.
Moreover, the following statements hold.
\begin{enumerate}
\item If $(\T_A,\F_A)$ is a split torsion pair, then
$(\T_{A'},\F_{A'})$ is a split torsion pair.
\item Inflation along $A\to A'$ preserves projective
dimension of finitely generated right $A'$-modules.
In particular, $\gldim A'\le\gldim A$.
\end{enumerate}
\end{lemma}

\begin{proof}
The idempotents $e_i$ with $i\in U$ form a complete set of pairwise orthogonal primitive idempotents of $A'$.
Since $A$ is basic, so is $A'$, and hence the Gabriel quiver $Q_{A'}$ of $A'$ has vertex set $U$.
Since $U$ is closed under predecessors, we have $uA(1-u)=0$, and hence $uA=A'$ and $uJ^2u=(uJu)^2$.
Thus, $\rad A'=uJu$. It follows that $Q_{A'}$ is the full subquiver of $Q_A$ on $U$.

Consider the adjoint pair
\[
F=Au\otimes_{A'}-\colon A'\text{-}\mathrm{mod}
\longrightarrow A\text{-}\mathrm{mod},
\quad\quad
G=u(-)\colon A\text{-}\mathrm{mod}
\longrightarrow A'\text{-}\mathrm{mod}.
\]
Indeed, for any $X\in A'\text{-}\mathrm{mod}$ and
$Y\in A\text{-}\mathrm{mod}$, there are natural isomorphisms
\[
\begin{aligned}
\Hom_A(Au\otimes_{A'}X,Y)
&\cong \Hom_{A'}(X,\Hom_A(Au,Y))\cong \Hom_{A'}(X,uY).
\end{aligned}\]
Since the unit of the adjunction $(F,G)$
\[
X\longrightarrow u(Au\otimes_{A'}X)
\cong uAu\otimes_{A'}X
=A'\otimes_{A'}X\cong X
\]
is an isomorphism, $F$ is fully faithful.

Let $X$ be an indecomposable left $A'$-module with
$\Hom_{A'}(X,A')\neq 0$.
Since $F$ is fully faithful, we have
\[
\End_A(F(X))\cong\End_{A'}(X).
\]
Thus $\End_A(F(X))$ is a local ring, and hence $F(X)$ is an indecomposable left $A$-module.
Moreover, since $F(A')=Au\otimes_{A'}A'\cong Au$, we have
\[\Hom_A(F(X),Au)=\Hom_A(F(X),F(A')) \cong\Hom_{A'}(X,A')\neq 0.\]
Since ${}_AA=Au\oplus A(1-u)$, it follows that $\Hom_A(F(X),A)\neq 0$.
Since $(\T_A,\F_A)$ is a split torsion pair, we have $F(X)\in\F_A$.
Thus there exists a monomorphism
\[ F(X)\hookrightarrow A^n\]
for some positive integer $n$.
Since $Au$ is a projective left $A$-module, the functor
$G=u(-)\cong\Hom_A(Au,-)$ is exact.
Applying $G$ to the above monomorphism and using $uA=A'$,
we obtain a monomorphism
\[
X\cong GF(X)\hookrightarrow G(A^n)
\cong (uA)^n=(A')^n.
\]
Hence $X$ is torsionless left $A'$-module.

We have shown that every indecomposable left $A'$-module
belongs to either $\T_{A'}$ or $\F_{A'}$.
Since $\Hom_{A'}(\T_{A'},\F_{A'})=0$, it follows from
the Krull--Schmidt theorem that $(\T_{A'},\F_{A'})$
is a split torsion pair.
This completes the proof of~\textup{(1)}.

For~\textup{(2)}, since $uA(1-u)=0$, the map
$\pi\colon A\longrightarrow A'$, $a\mapsto uau$, is a surjective algebra homomorphism.
We regard each right $A'$-module as a right $A$-module via $\pi$.
Since $A'=uAu=uA$ is a projective right $A$-module,
every projective resolution of a right $A'$-module $M$ over $A'$ is also a projective resolution over $A$.
Hence $\pd_{A^{\mathrm{op}}}M\leq\pd_{(A')^{\mathrm{op}}}M$.
Let $M$ and $N$ be finitely generated right $A'$-modules.
Take a projective resolution of $M$ over $A'$
\[
\cdots\longrightarrow P_2\longrightarrow P_1
\longrightarrow P_0\longrightarrow M\longrightarrow 0.
\]
This is also a projective resolution of $M$ over $A$.
Since $\pi$ is surjective, we have
$\Hom_{(A')^{\mathrm{op}}}(P_i,N)=\Hom_{A^{\mathrm{op}}}(P_i,N)$
for all $i\geq 0$.
Thus,
\[
\Ext_{(A')^{\mathrm{op}}}^i(M,N)
\cong\Ext_{A^{\mathrm{op}}}^i(M,N)
\quad\text{for all }i\geq 0.
\]
It follows that $\pd_{(A')^{\mathrm{op}}}M\leq\pd_{A^{\mathrm{op}}}M$.
Hence
$\pd_{A^{\mathrm{op}}}M=\pd_{(A')^{\mathrm{op}}}M$.
In particular, $\gldim A'\leq\gldim A$. This completes the proof of (2).
\end{proof}

\begin{lemma}\label{lem:component-corner}
Let $C$ be a strongly connected component of $Q_A$.
Then the Gabriel quiver $Q_{B_C}$ of $B_C$ is the full subquiver of $Q_A$ on $C$.
If a simple right $A$-module at a vertex of $C$ has finite projective dimension, its restriction to $B_C$ also has finite projective dimension.
\end{lemma}

\begin{proof}
Put $e=e_C$ and $B_C=eAe$. 
Since $C$ is a strongly connected component, no oriented path can leave $C$ and return to it. 
Hence $\rad B_C=eJe$ and $eJ^2e=(eJe)^2$.
Indeed, if $eJ(1-e)Je\ne0$, there would be an oriented path from a vertex of $C$ to a vertex outside $C$, and then back to $C$, which is  contradicted. 
Thus the Gabriel quiver of $B_C$ is the full subquiver of the Gabriel quiver $Q_A$ of $A$ on $C$.

Let $S_i$ be a simple right $A$-module with $i\in C$, and 
$\pd_A S_i<\infty$. 
Let
\[
0\longrightarrow P_n\longrightarrow\cdots
\longrightarrow P_1\longrightarrow P_0
\longrightarrow S_i\longrightarrow0
\]
be a minimal projective resolution of $S_i$.

Let $U$ be the set of all predecessors of vertices in $C$.
Then $U$ is closed under predecessors. 
The projective cover of $S$ is $e_iA$, and every composition
factor of $e_iA$ corresponds to a predecessor of $i$.
Hence $P_0$ is supported on $U$. 
Since each successive syzygy of $S_i$ is a submodule of the preceding projective cover, it is also supported on $U$. 
Applying the same observation to the projective covers of these syzygies shows that every $P_r$ is supported on $U$. 
In particular, each indecomposable projective summand of $P_r$ is of the form $e_jA$ with $j\in U$.

Now consider the exact functor $(-)e:\operatorname{Mod}\text{-}A\longrightarrow\operatorname{Mod}\text{-}B_C.$
For every indecomposable summand $e_jA$ of each $P_r$, we have $(e_jA)e=e_jAe.$
If $j\in C$, then $e_jAe=e_j(eAe)=e_jB_C$, which is a projective right $B_C$-module. 
If $j\notin C$, then $j\in U$, so there is an oriented path from $j$ to $C$. 
We claim that $e_jAe=0$. 
Indeed, if $e_jAe\ne0$, there would be an oriented path from $C$ to $j$. 
This would imply that $j$ and $C$ belong to
the same strongly connected component, contradicted.

Consequently, each $P_re$ is a projective right
$B_C$-module (possibly zero). 
Applying the exact functor $(-)e$ to the projective resolution of $S_i$, we obtain an exact sequence
\[
0\longrightarrow P_ne\longrightarrow\cdots
\longrightarrow P_1e\longrightarrow P_0e
\longrightarrow S_ie\longrightarrow0.
\]
Since $S_ie=S_i$, it gives a projective resolution of $S_i$ over $B_C$. Thus $\pd_{B_C}S_i<\infty.$
\end{proof}

A strongly connected component $C$ of a quiver $Q$ is called a \emph{source} if there is no arrow from a vertex outside $C$ to a vertex in $C$, and a \emph{sink} if there is no arrow from a vertex in $C$ to a vertex outside $C$.

Let $R$ be an Artin algebra and let $C$ be a strongly
connected component of the Gabriel quiver $Q_R$ of $R$.
We say that the \emph{simple-socle condition} holds for $C$ in $R$ if every finitely generated left $R$-module $X$ with $\soc X\cong S_i$ for some $i\in C$ and $\Hom_R(X,R)\neq 0$ is torsionless.

\begin{lemma}\label{lem:source}
Let $C$ be a sink strongly connected component of the Gabriel quiver of $A$. 
Suppose that every finitely generated left $A$-module $X$ with simple socle supported at a vertex of $C$ and $\Hom_A(X,A)\ne0$ is torsionless. 
Then every simple left $A$-module corresponding to a vertex of $C$ is torsionless.
\end{lemma}

\begin{proof}
Write $S_i=P_i/JP_i$. 
We first show that, for an arrow $j\to i$ in $C$,
torsionlessness of $S_j$ implies torsionlessness of $S_i$.

Since $\Ext_A^1(S_j,S_i)\ne0,$ there exists a nonsplit exact sequence
\[ \tag{$\star \star$} \label{starstar}
0\longrightarrow S_i
\xrightarrow{\iota}L
\xrightarrow{\pi}S_j
\longrightarrow0.
\]
We claim that $\soc L=\iota(S_i)$. 
Indeed, let $T$ be a simple submodule of $L$. 
If $T\not\subseteq\iota(S_i)$, $T\cap\iota(S_i)=0$, since both $T$ and
$\iota(S_i)$ are simple.
So the restriction $\pi|_T:T\longrightarrow S_j$ is injective, and therefore an isomorphism. 
It follows that $\pi (\pi|_T)^{-1}=1_{S_j}$, contradicting that (\ref{starstar}) is nonsplit.
Thus every simple submodule of $L$ is contained in $\iota(S_i)$.

Now suppose that $S_j$ is torsionless. 
Since $S_j$ is simple, an embedding into a finitely generated projective module yields an embedding $S_j\hookrightarrow A$, by composing with some coordinate projection. 
Composing this embedding with $\pi$, we obtain a nonzero map
\[
L\xrightarrow{\pi}S_j\hookrightarrow A.
\]
By assumption, $L$ is torsionless.
Since $\iota(S_i)$ is a submodule of $L$, it follows that $S_i$ is torsionless as well.

Now suppose that $C$ is a sink. 
Then $(1-e_C)Ae_C=0.$
It means that $P_i=Ae_i=e_CAe_i$ for every $i\in C$, so all composition factors of $P_i$ correspond to vertices in $C$. 
Since $P_i$ is nonzero and has finite length, it contains a simple submodule $S_s$ for some $s\in C$.
In particular, $S_s$ is torsionless.

Finally, since $C$ is strongly connected, there is an oriented path
\[
s=i_0\longrightarrow i_1\longrightarrow\cdots
\longrightarrow i_m=t
\]
for every $t\in C$. 
Passing on torsionlessness along the arrows of this path, we obtain that $S_{i_1},\ldots,S_{i_m}=S_t$ are all torsionless. 
Since $t$ is arbitrary, every simple left $A$-module corresponding to a vertex of $C$ is torsionless.
\end{proof}

\section{Strongly connected components containing oriented cycles}

\begin{proposition}\label{prop:sink}
Let $C$ be a strongly connected component of $Q_A$
containing an oriented cycle such that there is no
oriented path from any other strongly connected component containing an oriented cycle to $C$.
Let $U$ be the set of all predecessors of vertices in $C$, and put $R=e_UAe_U$.
Suppose that every finitely generated left $R$-module $X$ with $\soc_R X\cong\mathrm{top}(Re_i)$ for some $i\in C$ and $\Hom_R(X,R)\ne0$ is torsionless.
Then 
\begin{enumerate}
\item $C$ is a source in $Q_A$ and $B_C$ is left Kasch.
\item $B_C$ is self-injective.
\end{enumerate}
\end{proposition}

\begin{proof}
(1). \ By Lemma~\ref{lem:restriction}, $Q_R$ is the full subquiver of $Q_A$ on $U$.
Since every vertex in $U$ is a predecessor of some vertex of $C$, the strong connectivity of $C$ implies that there is no arrow from a vertex of $C$ to a vertex of $U\setminus C$.
Hence $C$ is a sink in $Q_R$. 
Moreover, the full subquiver on $U\setminus C$ is acyclic by assumption on $C$.
Put $e=e_C,p=1_R-e, $ and $ B=eRe=B_C$.
Since $C$ is a sink in $Q_R$, we have $pRe=0.$
By assumption and Lemma~\ref{lem:source}, every simple left $R$-module corresponding to a vertex of $C$ is torsionless.

We claim that $eRp=0.$
Suppose otherwise. 
Choose the first vertex $j$ in a topological ordering of $U\setminus C$ such that $L_j=eRe_j\ne0.$
Since $pRe=0$, $L_j$ is an $R$-submodule of $Re_j$, supported on $C$.
Choose a maximal submodule $N$ of $L_j$, set $S=L_j/N$, and let $f\colon L_j\twoheadrightarrow S$ be the canonical projection. 
Let $E$ be the injective envelope of $S$ over $R$. 
Put $I=eE.$
Observe that $I$ is the injective envelope of $S$ over $B$. 
Indeed, for every left $B$-module $Y$, regarded as an $R$-module via $r\mapsto ere$, we have $\Hom_R(Y,E)\cong\Hom_B(Y,I).$
Since inflation along $R\to B$ is exact, $I$ is injective over $B$. 
Furthermore, the essential extension $S\subseteq E$ induces an essential extension $S\subseteq I$. 
Thus $I=E_B(S)$.
By Lemma~\ref{lem:component-corner}, $Q_B$ is the full subquiver on $C$. 
Every vertex of $C$ lies on an oriented cycle, so each indecomposable projective right $B$-module $e_iB$ has nonzero radical. 
Thus, its dual $D(e_iB)$ is an indecomposable injective left $B$-module of length at least two. In particular, $S\subsetneq I$.
By Baer's Criterion, the composite $L_j\xrightarrow{f}S\hookrightarrow E$ extends to a homomorphism $g:Re_j\to E$. 
Set $X=I+\operatorname{im}g\subseteq E$. 
Since $\soc_R E=S$, we also have $\soc_R X=S$. 
Furthermore, $I\cap\operatorname{im}g=e(\operatorname{im}g)=g(L_j)=S.$
It follows that $X/\operatorname{im}g\cong I/S$.
As $I/S\ne0$, it has a maximal submodule $N'$ such that $(I/S)/N'$ is supported at a vertex of $C$, and hence is torsionless. 
Therefore, there is a nonzero homomorphism $I/S\to R$. 
Composing this map with the canonical projection $X\twoheadrightarrow X/\operatorname{im}g$, we obtain $\Hom_R(X,R)\ne0$. 
By assumption, $X$ is torsionless.
Thus, $X$ admits an embedding $\varphi:X\hookrightarrow P$ into a finitely generated projective left $R$-module. 
Write $P$ as a finite direct sum of indecomposable projectives $Re_t$. 
Since $\varphi$ is injective and $S\ne0$, at least one component $h:X\to Re_t$ of $\varphi$ is nonzero on $S$. 
As $S$ is essential in $I$, the restriction $h|_I$ is injective. 
We also have $h(I)\subseteq eRe_t$.
Now $hg:Re_j\to Re_t$ is nonzero on $L_j$. 
Hence both $e_jRe_t\ne0$ and $eRe_t\ne0$. 
Since $pRe=0$, it follows that $t\notin C$.
If $t\ne j$, the condition $e_jRe_t\ne0$ yields a path from $t$ to $j$ in $Q_R$. 
Since $C$ is a sink, this path lies entirely in $U\setminus C$, hence $t$ precedes $j$ in the chosen topological ordering.
But $eRe_t\ne0$, contradicting that the choice of $j$. Therefore $t=j$.
Now $j$ lies on no oriented cycle in $Q_R$, so $e_j(\rad R)e_j=0.$
Consequently, $\End_R(Re_j)$ is a division ring.
Since $hg\ne0$, it follows that $hg$ is an automorphism of $Re_j$. 
In particular, $(hg)(L_j)=L_j.$
On the other hand, $g(L_j)=S$, and $h|_I$ is injective.
Then $L_j=h(S)\subsetneq h(I)\subseteq L_j$, which is contradicted. This shows the claim.

Now we have shown that $eRp=0$. 
If an arrow in $Q_A$ enters $C$ from a vertex outside $C$, its source belongs to $U$, so the arrow also belongs to $Q_R$. 
This would give $eRp\ne0$, which is contradicted.
Thus $C$ is a source in $Q_A$.

Since $C$ is a source in $Q_A$, it is closed under predecessors.
Thus $U=C$, and hence $R=B_C$.
We have shown above that every simple left $R$-module embeds into $R$. 
Thus $R$ is left Kasch, hence $B_C$ is left Kasch.

(2). By (1), $B=B_C$ is left Kasch.
Let $M$ be an indecomposable injective left $B$-module. Its socle is a simple module corresponding to a vertex of $C$.
Since $M$ has finite length, it has a simple quotient.
By the left Kasch property, this quotient embeds into $B$. 
Composing the quotient map with this embedding, we obtain a nonzero homomorphism $M\to B$. 
Hence $\Hom_B(M,B)\ne0$.
By assumption, $\operatorname{soc}_B M\cong\operatorname{top}(Be_i)$ for some $i\in C$, so $M$ is torsionless.
It means that $M$ embeds into a finitely generated projective left $B$-module.
Since $M$ is injective, this embedding splits, so $M$ is projective.
Thus every indecomposable injective left $B$-module is projective.
Since the numbers of isomorphism classes of indecomposable injective and indecomposable projective left $B$-modules coincide, every indecomposable projective left $B$-module is also injective.
It follows that ${}_BB$ is injective.
Therefore $B$ is self-injective.
\end{proof}

\begin{lemma}\label{lem:incoming}
Suppose that $(\T_A,\F_A)$ is a split torsion pair.
Let $C$ be a source strongly connected component of $Q_A$ containing an oriented cycle. 
If $B=e_C A e_C$ is self-injective, then $e_C$ is in the central of $A$.
\end{lemma}

\begin{proof}
Put $J=\rad A$ and $P_i=Ae_i$. 
Since $C$ is source, $e_CA(1-e_C)=0$, and hence the $A$-submodule $(1-e_C)Ae_i$ of $P_i$ is contained in $JP_i$ for every $i\in C$.
Let $K$ be a nonzero submodule of $(1-e_C)Ae_i$.
Then $\mathrm{top}(P_i/K)=\frac{P_i/K}{J(P_i/K)}\cong \frac{P_i}{J(P_i)}$ is simple, hence $P_i/K$ indecomposable.

Assume that $P_i/K$ embeds into a finite direct sum of indecomposable projective modules $P_s$, i.e. there exists an injective map
\[
\varphi=(\varphi_s)_{s\in T}:P_i/K\longrightarrow\bigoplus_{s\in T}P_s.
\]
By the exactness of $e_C(-)$, we have $e_C(P_i/K)\cong e_C(P_i)/e_C(K)\cong e_C(P_i)$, since $e_C(-)$ annihilates $(1-e_C)Ae_i$. Applying $e_C(-)$ to $\varphi$, we obtain an embedding
\[
\iota=(\iota_t)_{t\in T\cap C}:Be_i=e_C(P_i/K)\longrightarrow
\bigoplus_{t\in T\cap C}Be_t.
\]
Since $B$ is self-injective, $\iota$ is split. 
Let $\pi=(\pi_t)_{t\in T\cap C}:\bigoplus_{t\in T\cap C}Be_t\to Be_i$ be a left inverse of $\iota$. 
We have $1_{Be_i}=\pi\iota=\sum_{t\in T\cap C}\pi_t\iota_t$. 
Since $\End_B(Be_i)$ is local, there exists $t\in T\cap C$ such that $\pi_t\iota_t$ is an automorphism of $Be_i$.

Note that $\Hom_B(Be_t,Be_i)\cong e_tAe_i\cong\Hom_A(P_t,P_i)$. 
Thus $\pi_t:Be_t\to Be_i$ can be extended to an $A$-module map $\widetilde{\pi}_t:P_t\to P_i$. 
Let $q:P_i\to P_i/K$ be the canonical quotient map.
Then the composite $h=\widetilde{\pi}_t\varphi_tq:P_i\to P_i$ restricts on $Be_i$ to $\pi_t\iota_t$, and hence induces an automorphism of $Be_i$.
Since $\End_A(P_i) \cong (e_iAe_i)^{\mathrm{op}}\cong \End_B(Be_i)$ and $Be_i=e_CP_i$, it induces an isomorphism
\[
\begin{aligned}
\End_A(P_i)&\longrightarrow\End_B(Be_i),\\
h&\longmapsto h|_{Be_i}.
\end{aligned}
\]
We have known that $h|_{Be_i}=\pi_t\iota_t$ is an automorphism, so is $h$.
However, since $q(K)=0$ and $h=\widetilde{\pi}_t\varphi_tq$, $h(K)=0$, hence $K=0$. 
This contradicts that $K\ne0$. 

It means that $P_i/K$ cannot embed into a finite direct sum of indecomposable projective modules.
Therefore, it is not torsionless.
Since $(\T_A,\F_A)$ is a split torsion pair and $P_i/K$ is indecomposable, $P_i/K\in\mathcal T_A$.

It follows that every nonzero map $P_i\to P_t$ is injective on $(1-e_C)Ae_i$. 
Otherwise, its restriction to this submodule would have a nonzero kernel $K$, and then induce a nonzero map $P_i/K\to P_t$, contradicting that $\Hom_A(\mathcal T_A,\mathcal F_A)=0$.
In particular, every arrow $i'\to i$ in $C$ induces an injection $(1-e_C)Ae_i\to(1-e_C)Ae_{i'}$, given by right multiplication by a corresponding nonzero element of $e_iJe_{i'}$. 

Since every vertex of $C$ lies on a closed oriented walk of positive length, composing these injections along such a walk gives an injective endomorphism of $(1-e_C)Ae_i$, induced by right multiplication by an element of $J^n$, where $n>0$ is the length of the walk. 
But $J^n=0$ when $n$ is large enough. 
Hence $(1-e_C)Ae_i=0$ for every $i\in C$.
Therefore $(1-e_C)Ae_C=0$. 

Together with $e_CA(1-e_C)=0$, this shows that $e_C$ is in the central of $A$.
\end{proof}

\Needspace{7\baselineskip}
\section{Proofs of Theorems A and B}

\begin{lemma}\label{lem:kasch}
If $B$ is a left Kasch Artin algebra, then every finitely generated right $B$-module of finite projective dimension is projective.
\end{lemma}

\begin{proof}
This is the dual of the finitistic injective dimension statement for left Kasch algebras recalled in \cite[Section~2.4]{Ringel}. 
Here is a proof for finitely generated modules.
Suppose that $M$ is a finitely generated right $B$-module of finite projective dimension $n>0$.
Take a minimal projective resolution of $M$ in $\mathrm{mod}B$:
\[
0\longrightarrow P_n\xrightarrow{d_n}P_{n-1}
\longrightarrow\cdots\longrightarrow P_0
\longrightarrow M\longrightarrow0.
\]
Applying $(-)^*=\Hom_{B^{\mathrm{op}}}(-,B)$, we obtain $\Ext^n_{B^{\mathrm{op}}}(M,B)=\operatorname{coker}d_n^*.$
Since the resolution is minimal, $\operatorname{im}d_n^*\subseteq\rad(P_n^*)$, hence $\Ext^n_{B^{\mathrm{op}}}(M,B)\ne0$.

Regard $\Ext^n_{B^{\mathrm{op}}}(M,B)$ as a left $B$-module.
Since each $P_i$ is finitely generated projective, the natural biduality isomorphisms $P_i^{**}\cong P_i$ gives
\[
\Ext^n_{B^{\mathrm{op}}}(M,B)^*\cong\ker(d_n^{**})
\cong\ker d_n=0.
\]
On the other hand, $\Ext^n_{B^{\mathrm{op}}}(M,B)\ne0$ has a simple quotient embedding into ${}_BB$ since $B$ is left Kasch. 
Composing the quotient map with this embedding yields a nonzero homomorphism $\Ext^n_{B^{\mathrm{op}}}(M,B)\to B$, contradicting $\Ext^n_{B^{\mathrm{op}}}(M,B)^*=0$.
Therefore $M$ is projective.
\end{proof}

\begin{proof}[Proof of Theorem~\ref{thm:acyclicity}]
If the Gabriel quiver of $A$ is acyclic, then each strongly connected component $C$ consists of a single vertex $i$. Since no oriented cycle passes through $i$, we have $\operatorname{rad} B_C = e_iJe_i = 0$.
Thus $B_C$ is semisimple, and hence is left Kasch and has a projective simple right module.

Conversely, suppose that $Q_A$ contains an oriented cycle, and let $C$ be a strongly connected component containing such a cycle. 
By condition~\textup{(2)} and Lemma~\ref{lem:kasch},
there exists a projective simple right $B_C$-module $DS_i$ at some vertex $i$ of $C$, where $S_i$ denotes the simple left $B_C$-module at $i$.
By Lemma~\ref{lem:component-corner}, $Q_{B_C}$ is the full subquiver of $Q_A$ on $C$.
Since $C$ is strongly connected and contains an oriented cycle,
there is an arrow $j\to i$ in $C$, and hence
\[
\operatorname{Ext}_{B_C^{\mathrm{op}}}^1(DS_i,DS_j)\neq 0.
\]
This leads to a contradiction.
Hence the Gabriel quiver of $A$ is acyclic.
\end{proof}

\begin{proof}[Proof of Corollary~\ref{cor:spherical}]
Suppose $A$ is spherical and its Gabriel quiver $Q_A$ has an oriented cycle. 
Choose a strongly connected component $C$ of $Q_A$ containing an oriented cycle such that there is no oriented path from any other strongly connected component containing an oriented cycle to $C$. 
Let $U$ be the set of all predecessors of vertices in $C$ and put $R=e_UAe_U$.

By Lemmas~\ref{lem:ext}, the pair $(\T_A,\F_A)$ is a split torsion pair, and hence the pair $(\T_R,\F_R)$ is a split torsion pair by Lemma~\ref{lem:restriction}\textup{(1)}. 
Thus, the simple-socle condition holds for $C$. 
By Proposition~\ref{prop:sink}\textup{(1)}, $B_C$ is left Kasch.

Since $A$ is spherical, every simple right $A$-module has finite projective dimension.
It follows from Lemma~\ref{lem:component-corner} that there is a simple right $B_C$-module of finite projective dimension,
and $Q_{B_C}$ is the full subquiver of $Q_A$ on $C$.
In particular, $C$ is the unique strongly connected component
of $Q_{B_C}$.
Applying Theorem~\ref{thm:acyclicity} to $B_C$, we have that $Q_{B_C}$ is an acyclic quiver, contradicting the choice of $C$. 

The cospherical case follows by passing to the opposite algebra.
\end{proof}

\begin{proof}[Proof of Theorem~\ref{thm:decomposition}]
The implication \textup{(2)}$\Rightarrow$\textup{(1)}
follows immediately from Lemma~\ref{lem:ext}. 
To prove the converse, we adapt the argument in \cite[Corollary~3.6 and proof of Theorem~3.1]{BHMPT}. 
Assume \textup{(1)} and let $M$ be an indecomposable right $A$-module with $\pd M\ge2$. 
Take a projective cover $\pi:P\to M$ with kernel $\Omega M$. 
By Lemma~\ref{lem:ext}, $\Ext^1_{A^{\mathrm{op}}}(M,P)=0$. 

Applying $\Hom_{A^{\mathrm{op}}}(-,P)$ to the short exact sequence $0\longrightarrow\Omega M\xrightarrow{\iota}P \xrightarrow{\pi}M\longrightarrow0$
yields an exact sequence
\[\Hom_{A^{\mathrm{op}}}(P,P) \xrightarrow{\iota^*} \Hom_{A^{\mathrm{op}}}(\Omega M,P) \longrightarrow\Ext^1_{A^{\mathrm{op}}}(M,P)=0.\]
Let $f\colon\Omega M\longrightarrow\Omega M$ be an arbitrary endomorphism.
Since $\iota^*$ is surjective, there exists an endomorphism $g\colon P\longrightarrow P$ such that $g\iota=\iota f$.
Thus $\pi g\iota=\pi\iota f=0$, and hence $g$ induces an endomorphism $h\colon M\longrightarrow M$ such that the following diagram of short exact sequences commutes:
\[ \xymatrix@R=0.7cm{ 0\ar[r]&\Omega M\ar[r]^{\iota}\ar[d]_{f}& P\ar[r]^{\pi}\ar[d]_{g}& M\ar[r]\ar[d]_{h}&0\\ 0\ar[r]& \Omega M\ar[r]^{\iota}& P\ar[r]^{\pi}& M\ar[r]&0.}\]

Since $M$ is indecomposable, $\End_{A^{\mathrm{op}}}(M)$ is local, and hence either $h$ or $1_M-h$ is invertible.
If $h$ is invertible, then $\pi g=h\pi$ is surjective.
Since $\pi$ is a projective cover, $g$ is epic, and hence $g$ is an automorphism. Thus, $f$ is also an automorphism.
If $1_M-h$ is invertible, similarly we have that $1_P-g$ and $1_{\Omega M}-f$ are invertible.
Therefore $\End_{A^{\mathrm{op}}}(\Omega M)$ is local, and hence $\Omega M$ is indecomposable.

For $0<i<\pd M$, by induction, $\mathrm{pd}\ {\Omega^{i-1}M}\ge 2$ and $\Omega^{i-1}M$ is indecomposable. By Lemma~\ref{lem:ext} we have
\[\Ext^i_{A^{\mathrm{op}}}(M,A)\simeq \Ext^1_{A^{\mathrm{op}}}(\Omega^{i-1}M,A)=0.\]
This proves \textup{(2)}, including the case $\pd M=\infty$.

We next prove \textup{(1)}$\Rightarrow$\textup{(3)}. 
If $Q_A$ is acyclic, we take $S=0$ and $H=A$.
Suppose that $Q_A$ contains an oriented cycle.
Choose a strongly connected component $C$ of $Q_A$ containing an oriented cycle such that there is no oriented path from any other strongly connected component containing an oriented cycle to $C$.
Let $U$ be the set of all predecessors of vertices in $C$ and put $R=e_UAe_U$. 
Since $U$ is closed under predecessors, it follows from Lemma~\ref{lem:restriction}\textup{(1)} that $(\T_R,\F_R)$ is a split torsion pair in $R\text{-}\mathrm{mod}$.
Hence $C$ satisfies the simple-socle condition in $R$.
By Proposition~\ref{prop:sink}, $C$ is a source in $Q_A$ and $B_C$ is self-injective.
By Lemma~\ref{lem:incoming}, $e_C$ is central in $A$, and hence $e_CA(1-e_C)=(1-e_C)Ae_C=0$. 
Thus $C$ is a connected component of $Q_A$.
Moreover, \[A\cong B_C\times (1-e_C)A(1-e_C).\]
Put $A'=(1-e_C)A(1-e_C)$.
Since $C$ is a connected component of $Q_A$, the complement of $C$ in $Q_A$ is closed under predecessors, and hence it follows from Lemma~\ref{lem:restriction}
\textup{(1)} that $(\T_{A'},\F_{A'})$ is a split torsion pair.
Repeating this argument, we obtain a decomposition
$A\cong S\times H$, where $S$ is the product of the self-injective algebras $B_C$ as $C$ ranges over all strongly connected components of $Q_A$ containing an oriented cycle. 
$Q_H$ is acyclic, and $(\T_H,\F_H)$ is a split torsion pair.

If $H\neq 0$, it remains to show that $H$ is spherical.
Since $Q_H$ is acyclic, we may label its vertices
$1,\ldots,r$ so that $i>j$ whenever there is an arrow
$i\to j$.
Then $e_i(\rad H)e_j=0$ whenever $i\geq j$.
It follows from \cite[Theorem~4.1]{Chase} that
$\gldim H<\infty$.
Since $(\T_H,\F_H)$ is a split torsion pair, applying
the implication \textup{(1)}$\Rightarrow$\textup{(2)}
to $H$ shows that $H$ is spherical.

Finally, we prove \textup{(3)}$\Rightarrow$\textup{(2)}.
Let $M$ be an indecomposable finitely generated right $A$-module.
Note that $A\cong S\times H$. If $M$ is an indecomposable right $S$-module, since $S$ is self-injective, (2) holds.
If $M$ is an indecomposable right $H$-module, since $H$ is spherical, (2) holds.
\end{proof}

\begin{corollary}\label{cor:infinite-pd}
Suppose that $(\T_A,\F_A)$ is a split torsion pair.
Then a simple right $A$-module has infinite projective
dimension if and only if the corresponding vertex of
$Q_A$ lies on an oriented cycle.
\end{corollary}

\begin{proof}
Let $DS_i$ be the simple right $A$-module corresponding to a vertex $i$ of $Q_A$.

Suppose first that $i$ lies on an oriented cycle.
Let $C$ be the strongly connected component of $Q_A$ containing $i$.
By Theorem~\ref{thm:decomposition}, $B_C$ is a self-injective direct factor of $A$ and hence is left Kasch.
By Lemma~\ref{lem:component-corner}, $Q_{B_C}$ is the full subquiver of $Q_A$ on $C$.
Since $i$ lies on an oriented cycle in $C$, there exists an arrow $j\to i$ in $Q_{B_C}$.
Hence 
\[\Ext_{B_C^{\mathrm{op}}}^1(DS_i,DS_j)
\cong\Ext_{B_C}^1(S_j,S_i)\neq 0.\]
Thus $DS_i$ is not projective as a right $B_C$-module.
It follows from Lemma~\ref{lem:kasch} that
$\pd_{B_C^{\mathrm{op}}}DS_i=\infty$, and hence $\pd_{A^{\mathrm{op}}}DS_i=\infty$.

Suppose now that $i$ does not lie on any oriented cycle in $Q_A$.
By Theorem~\ref{thm:decomposition}, write $A\cong S\times H$, where $S$ is the product of the algebras $B_C$ as $C$ ranges over all strongly connected components of $Q_A$ containing an oriented cycle and $H$ is spherical.
Hence $i$ is a vertex of $Q_H$. 
Regard $DS_i$ as a simple right $H$-module.
Since $\gldim H<\infty$, we have
$\pd_{A^{\mathrm{op}}}DS_i =\pd_{H^{\mathrm{op}}}DS_i<\infty$.
\end{proof}

\end{document}